\documentclass[11pt,a4paper]{article}
\usepackage{graphicx}
\usepackage[T1]{fontenc}
\usepackage[utf8]{inputenc}
\usepackage[english]{babel}
\usepackage{lmodern}
\usepackage{amsmath,amssymb,amsthm}
\usepackage{mathrsfs}
\usepackage[margin=3cm]{geometry}
\usepackage{microtype}
\usepackage[colorlinks=true,linkcolor=blue,citecolor=blue,urlcolor=blue]{hyperref}
\newtheorem{theorem}{Theorem}[section]
\newtheorem{lemma}[theorem]{Lemma}
\newtheorem{corollary}[theorem]{Corollary}
\newtheorem{proposition}[theorem]{Proposition}
\theoremstyle{definition}
\newtheorem{definition}[theorem]{Definition}
\newtheorem{example}[theorem]{Example}
\theoremstyle{remark}
\newtheorem{remark}[theorem]{Remark}
\newcommand{\Z}{\mathbb Z}
\newcommand{\R}{\mathbb R}
\newcommand{\Max}{\operatorname{Max}}

\title{Expansive North--South Dynamics\\on Topological Spaces and Commutative Rings}
\author{Alfonso Artigue\thanks{%
		DMEL,
		CenUR Litoral Norte,
		Universidad de la República,
		Paysandú, Uruguay.\\
		Email: \texttt{aartigue@litoralnorte.udelar.edu.uy}.}
\and Mariana Haim
\thanks{
CMAT,
Facultad de Ciencias,
Universidad de la República,
Montevideo, Uruguay.\\
Email: \texttt{negra@cmat.edu.uy}}
\and Jos\'e Pedro Mari\~no
\thanks{MEDIA, CURE, 
	Universidad de la República,
	Treinta y Tres, Uruguay.\\ 
	Email: \texttt{jmarinopasc@gmail.com}.}}
 
\date{\today}
\begin{document}
\maketitle
\begin{abstract}
	We prove that a refinement-expansive homeomorphism
	with a north--south structure on a compact $T_1$ space
	has finitely many orbits and that the space is metrizable.
We also introduce a notion of north–south structure for a ring automorphism and show that the passages from compact spaces to rings of continuous functions and from rings to their maximal spectra are compatible with the north–south structures in each setting.
Finally, we construct examples of algebraic north–south structures on rings that are not isomorphic to rings of continuous functions and study their algebraic expansivity.
\end{abstract}
\section{Introduction}

The study of expansive automorphisms of commutative rings initiated in \cite{AH} provides an algebraic framework for investigating ideas from topological dynamics. Its definition replaces open covers by families of ideals generating the ring and intersections by ideal products.
It builds on the open-cover formulation of expansivity developed in \cite{AAM}, which allows one to study expansive homeomorphisms beyond the setting of compact metric spaces. The purpose of the present paper is to continue this investigation through north--south dynamics and their algebraic counterparts. Roughly speaking, a north-south dynamic has exactly two fixed points, called poles, and all the nonpole points travel from one pole to the other. 

Two connections established in \cite{AH} motivate this approach. For a compact metric space $X$, expansivity of a homeomorphism $h\colon X\to X$ is equivalent to algebraic expansivity of the induced automorphism of the ring $C(X)$ of real-valued continuous functions. For a general commutative ring $R$, algebraic expansivity of an automorphism implies refinement expansivity of its induced homeomorphism on the maximal spectrum $\Max(R)$. These results provide both a source of algebraic examples and a way to obtain conditions on a ring from the dynamics of its maximal ideals.

The structural results in \cite{AH} primarily concern situations with finitely many maximal ideals. In particular, that paper characterizes rings admitting a $0$-expansive automorphism and proves that a ring admitting a positively expansive automorphism has finitely many maximal ideals. Here we take a further step by considering north--south systems, whose expansive models may have countably infinitely many points. This gives a concrete setting in which to investigate algebraic expansivity beyond the finite-spectrum case.

For applications to rings, the compact metric setting is not sufficient. The
maximal spectrum of a commutative ring, equipped with the Zariski topology, is always
compact and T1, but need not be Hausdorff. The compact T1 setting is therefore dictated by the intended algebraic application,
rather than by a purely topological generalization. 
The prime spectrum is another natural setting for studying the induced dynamics: with the Zariski topology, it is compact and $T_0$, but in general not $T_1$. 
Since our topological techniques work for compact $T_1$ spaces, 
we focus here on the maximal spectrum.
 

We formulate a topological north--south structure in a form suited to translation into ideal-theoretic conditions. In Theorem~\ref{thm:NS-structure} we show that a refinement-expansive homeomorphism with such a structure on a compact $T_1$ space has a particularly simple form: the space is metrizable, every point other than the two poles is isolated and there are finitely many orbits. We show in  Theorem \ref{thm:metric-classification} that in the compact metric setting, our formulation of north-south structure is equivalent to the usual definition.

We then introduce a notion of algebraic north--south structure for ring automorphisms and 
we show that it induces a topological north--south structure on the maximal spectrum.
Combining this fact with the transfer of expansivity from \cite{AH}, we apply the
results in Section~\ref{sec:dospuntodos} to conclude that, if the automorphism is
algebraically expansive, then its maximal spectrum is metrizable, all
maximal ideals other than the two poles are isolated, and they form finitely many orbits, see Corollary~\ref{cor:algebraic-NS-structure}.

In order to classify the algebraic expansive north-south structures, we extended our families of examples beyond the rings $C(X)$. In particular, we give algebraically expansive realizations
of each north-south expansive homeomorphism, 
by constructing a sequence ring over a product of local rings, one for each nonfixed
orbit, with endpoint values taken in a common local subring.

The failure of the converse to the transfer of
expansivity to the maximal spectrum already appears
in \cite[Remark~4.8]{AH}: there is a ring with two
maximal ideals whose identity is not algebraically
expansive, although the induced homeomorphism on its maximal spectrum
is expansive.
Here we show that this distinction persists for
north--south dynamics with nonfixed orbits.
We explicitly construct an automorphism with an
algebraic north--south structure whose induced homeomorphism on the maximal spectrum is conjugate to the expansive model with two
nonfixed orbits, but which is not algebraically
expansive;
see Proposition~\ref{prop:not-alg-expansive}.

The paper is organized as follows. Section~\ref{sec:topology} develops the topological north--south structure and proves the structure theorem. Section~\ref{sec:algebraic-NS} introduces its algebraic counterpart and derives the consequences for maximal spectra. Section~\ref{sec:counterexample} gives a general construction of algebraic north--south automorphisms and specializes it to obtain the examples.

\section{Topological north--south structures}
\label{sec:topology}

A homeomorphism $h\colon X\to X$ of a compact space
	has \emph{pointwise north--south dynamics} \cite{EM} if there
	exist distinct fixed points $p_-,p_+\in X$ such that
	\[
	h^n(x)\longrightarrow p_+
	\quad\text{for every }x\neq p_-,
	\qquad
	h^{-n}(x)\longrightarrow p_-
	\quad\text{for every }x\neq p_+,
	\]
	as $n\to+\infty$.
	The points $p_-,p_+$ are called the \emph{poles}. 

In this section we formulate
north--south behavior in terms of neighborhoods of
the poles.
Throughout this article, \emph{compactness} refers to the property that every open cover has a finite subcover (with no Hausdorff assumption).

\begin{definition}
\label{def:NS}
Let $h\colon X\to X$ be a homeomorphism of a compact space.
An \emph{NS structure} for $h$ is a quadruple $(p_-,p_+,U_-,U_+)$, where
$p_-,p_+\in X$ are distinct points and $U_-,U_+\subset X$ are open
neighborhoods of $p_-,p_+$, respectively, such that:
\begin{enumerate}
\item $U_-\cup U_+=X$;
\item
\[
\bigcap_{k\geq0}h^{-k}(U_-)=\{p_-\},
\qquad
\bigcap_{k\geq0}h^k(U_+)=\{p_+\};
\]
\item $h^{-1}(U_-)\cap U_+=\varnothing$.
\end{enumerate}
The points $p_-,p_+$ are called the \emph{poles} of the structure. For $x\in X$, the subset $\{h^i(x): i\in \mathbb Z\}$ is called the \emph{orbit} of $X$.
\end{definition}

\begin{remark}
\label{rem:NS-inclusions}
Conditions (1) and (3) imply
\[
h^{-1}(\overline{U_-})\subset U_-
\qquad\text{and}\qquad
h(\overline{U_+})\subset U_+.
\]
Indeed, by (3), $h^{-1}(U_-)\subset X\setminus U_+$. The set $X\setminus U_+$ is closed,
since $U_+$ is open, so it also contains $\overline{h^{-1}(U_-)}$. Since $h$ is a
homeomorphism, $h^{-1}(\overline{U_-})=\overline{h^{-1}(U_-)}\subset X\setminus U_+$,
and by (1), $X\setminus U_+\subset U_-$.
Applying $h$ to (3) gives $U_-\cap h(U_+)=\varnothing$,
so $h(\overline{U_+})=\overline{h(U_+)}\subset X\setminus U_-\subset U_+$,
again by (1).
\end{remark}

An NS structure implies pointwise north--south
dynamics, as shown in Proposition \ref{prop:NS-closures}. On compact metric spaces both formulations are
equivalent
(Theorem~\ref{thm:metric-classification}). 
For general compact $T_1$ spaces, the pointwise north-south property does not imply the existence of an NS structure (Example~\ref{exa:pointwise-NS-T1}). We therefore retain the distinction throughout.

\subsection{Preliminary properties}

Next proposition shows that an NS structure gives rise to a north--south dynamics, as well as neighborhood bases at the poles
and uniform convergence on compact sets avoiding the
opposite pole.

\begin{proposition}
	\label{prop:NS-closures}
	Suppose that $h$ has an NS structure.
	Then both poles are fixed and
	\[
	\bigcap_{k\geq0}h^{-k}(\overline{U_-})=\{p_-\},
	\qquad
	\bigcap_{k\geq0}h^k(\overline{U_+})=\{p_+\}.
	\]
	The families
	\[
	\{h^{-k}(U_-)\}_{k\geq0},
	\qquad
	\{h^k(U_+)\}_{k\geq0}
	\]
	are neighborhood bases at the respective poles.
	Moreover, for every compact
	$K\subset X\setminus\{p_-\}$ and every open
	neighborhood $V$ of $p_+$, there exists $m\geq0$
	such that
	\[
	h^j(K)\subset V,\qquad \mbox{ for all } j\geq m.
	\]
	The analogous backward statement holds for compact
	sets avoiding $p_+$.
	In particular, $h$ has pointwise north--south dynamics.
\end{proposition}

\begin{proof}
	The sets $h^k(U_+)$ decrease, so applying $h$ to
	their intersection gives $h(p_+)=p_+$. 
    By Remark \ref{rem:NS-inclusions} we have $h^{-1}(\overline{U_-})\subset U_-$ and
	$h(\overline{U_+})
	\subset U_+$.
	These inclusions and their iterates prove the
	assertions about intersections of closures.
    
    If $V$ is an open neighborhood of $p_+$, the
	decreasing closed sets
	\[
	h^k(\overline{U_+})\cap(X\setminus V)
	\]
	have empty intersection.
	Compactness implies that one is empty, hence
	$h^k(U_+)\subset h^k(\overline{U_+}) \subset V$ for some $k$.
	
	Finally, if $x\neq p_-$, some $h^\ell(x)$ lies
	outside $U_-$ and hence in $U_+$.
	Thus the increasing open family
	$\{h^{-\ell}(U_+)\}_{\ell\geq0}$ covers $K$.
	By compactness,
	$h^{\ell_0}(K)\subset U_+$
	for some $\ell_0$.
	Choose $a$ with $h^a(U_+)\subset V$.
	Monotonicity of the inclusion gives
	\[
	h^j(K)\subset V,\qquad \mbox{ for all } j\geq\ell_0+a.
	\]
	Apply the same arguments to $h^{-1}$ for the
	antipodal statements.
	Taking singleton compact sets gives the pointwise
	north--south convergence conditions.
\end{proof}
We provide now a family of examples of north–south dynamics which is important for our purposes.
\begin{example}[NS models]
\label{def:NS-models}
For each integer $\nu\geq1$, let
\[
Y_\nu=
\{q_-,q_+\}
\cup
\{y_{i,j}:1\leq i\leq\nu,\ j\in\Z\},
\]
where
\[
q_-=(-1,0),
\qquad
q_+=(1,0),
\qquad
y_{i,j}
=
\left(
\frac{j}{1+|j|},
\frac{i}{1+|j|}
\right),
\]
and give $Y_\nu$ the subspace topology inherited
from $\R^2$.
Define $\tau_\nu\colon Y_\nu\to Y_\nu$ by
\[
\tau_\nu(q_-)=q_-,
\qquad
\tau_\nu(q_+)=q_+,
\qquad
\tau_\nu(y_{i,j})=y_{i,j+1}.
\]
For $\nu=0$, let $Y_0=\{q_-,q_+\}$ with the
discrete topology and let $\tau_0$ be the identity.\\

Each \((Y_\nu,\tau_\nu)\) is a pointwise north–south dynamical system, with attracting pole \(q_+\) and repelling pole \(q_-\). We call $(Y_\nu,\tau_\nu)$ the
\emph{NS model with $\nu$ nonfixed orbits}.

\end{example}

\begin{remark}
\label{rem:NS-model-properties}
For every $\nu\geq0$, the space $Y_\nu$ is compact, metrizable and countable, its
nonpole points are isolated, and $y_{i,j}\to q_\pm$ as $j\to\pm\infty$. Moreover,
$\tau_\nu$ has an NS structure, with $U_-=\{q_-\}\cup\{y_{i,j}:j\leq0\}$ and
$U_+=\{q_+\}\cup\{y_{i,j}:j\geq0\}$. 
The details are straightforward.
\end{remark}

\subsection{The structure theorem}
\label{sec:dospuntodos}

The aim of this section is to prove that expansivity restricts the possible orbit structure
of a north--south system. We express expansivity in terms of open covers, so that no metric assumption is needed, and show that every expansive homeomorphism with an NS structure is conjugate to one of the NS models.

For families of subsets $\mathcal A,\mathcal B$,
write $\mathcal A\prec\mathcal B$ if every member
of $\mathcal A$ is contained in some member of
$\mathcal B$.
For finitely many covers put
\[
\bigvee_{i=1}^r\mathcal U_i
=
\{U_1\cap\cdots\cap U_r:U_i\in\mathcal U_i\}.
\]
Empty members may be omitted.
For a homeomorphism $h$, write
$h^j(\mathcal U)=\{h^j(U):U\in\mathcal U\}$.

\begin{definition}[\cite{AAM}]
	A homeomorphism $h\colon X\to X$ of a compact space
	is \emph{refinement expansive} if some finite open
	cover $\mathcal U$ satisfies the following condition:
	for every finite open cover $\mathcal V$, there
	exists $r\geq0$ such that
	\[
	\bigvee_{j=-r}^r h^{-j}(\mathcal U)
	\prec\mathcal V.
	\]
	Such a cover $\mathcal U$ is an \emph{expansivity cover}.
\end{definition}
Recall that a homeomorphism $h\colon X\to X$ of a metric space is \emph{expansive}
if there exists $c>0$ such that, for all $x,y\in X$,
\[
d\bigl(h^n(x),h^n(y)\bigr)\leq c\quad\text{for every } n\in\Z
\qquad\Longrightarrow\qquad x=y.
\]
On compact metric spaces refinement expansivity is equivalent to expansivity; see \cite{AAM,AH}.

\begin{remark}
	\label{rem:orbit-expansivity}
	By \cite[Theorem~3.12]{AAM}, on a $T_1$ space
	every expansivity cover $\mathcal U$ separates
	distinct points along their orbits: if $x,y\in X$
	satisfy
	\[
	\text{for every }j\in\Z,\text{ there exists }
	U_j\in\mathcal U
	\text{ such that }h^j(x),h^j(y)\in U_j,
	\]
	then $x=y$.
	Here the member $U_j$ may depend on $j$.
	This is the \emph{orbit-expansivity} property.
\end{remark}

\begin{theorem}
\label{thm:NS-structure}
Let $X$ be a compact $T_1$ space and let $h\colon X\to X$ be a homeomorphism with an
NS structure. The following are equivalent:
\begin{enumerate}
\item[(1)] $h$ is refinement expansive;
\item[(2)] $h$ has finitely many orbits;
\item[(3)] $(X,h)$ is conjugate to an NS model $(Y_\nu,\tau_\nu)$ for some integer $\nu\geq0$.
\end{enumerate}
In this case $\nu$ is the number of nonpole orbits, and it is uniquely determined by
$h$. Moreover, $X$ is metrizable and countable (it has exactly $\nu+2$ orbits, and it
is finite if and only if $\nu=0$), and every point other than the two poles is isolated.
\end{theorem}

\begin{proof}
Throughout, fix an NS structure $(p_-,p_+,U_-,U_+)$ for $h$. By Proposition~\ref{prop:NS-closures} the poles are fixed, so the set of nonpole points is $h$-invariant, and $h^j(x)\to p_+$ and $h^{-j}(x)\to p_-$ as $j\to+\infty$ for every nonpole point $x$.

$(1\to 2)$. Assume first that $h$ is refinement expansive, and let $\mathcal U$ be an expansivity cover. In this paragraph we show that every compact set $K\subset X\setminus\{p_-,p_+\}$ is finite. Choose $V_-,V_+\in\mathcal U$ containing $p_-$ and $p_+$, respectively. By Proposition~\ref{prop:NS-closures} there is $m\ge0$ such that
\[
h^j(K)\subset V_+\quad(j>m),
\qquad
h^j(K)\subset V_-\quad(j<-m).
\]
Consider the finite cover of $K$ given by the sets
\[
K\cap\bigcap_{j=-m}^{m}h^{-j}(V_j),
\qquad V_j\in\mathcal U\ \text{ for }-m\le j\le m.
\]
Each of these sets contains at most one point. Indeed, if $x$ and $y$ belong to the same one, then $h^j(x)$ and $h^j(y)$ lie in a common member of $\mathcal U$ for $|j|\le m$ by construction, for $j>m$ because both lie in $V_+$, and for $j<-m$ because both lie in $V_-$. Remark~\ref{rem:orbit-expansivity} then gives $x=y$. Hence $K$ is finite.

To see that there are only finitely many orbits put $A=h^{-1}(U_-)$ and $B=h(U_+)$. Condition (3) of Definition~\ref{def:NS} gives $h(A)\cap B=\varnothing$, and since $A\subset h(A)$ by Remark~\ref{rem:NS-inclusions}, also $A\cap B=\varnothing$. Let $x$ be a nonpole point. Since $A$ is a neighborhood of $p_-$ and $B$ is a neighborhood of $p_+$, some point of the orbit of $x$ lies in $A$, and later iterates enter $B$. Starting from a point of the orbit in $A$, consider its first forward iterate outside $A$; it belongs to $h(A)$, hence not to $B$. Thus every nonpole orbit meets $K_1=X\setminus(A\cup B)$, which is compact and contains no pole, hence finite by the previous paragraph. Since distinct orbits are disjoint, there are finitely many nonpole orbits.

$(2\to 3)$. To prove (3) we first notice that no nonpole point $x$ is periodic: otherwise a subsequence of $(h^j(x))_j$ would be constant, equal to $x$, and would converge to $p_+$; but $X\setminus\{x\}$ is an open neighborhood of $p_+$ (because $X$ is $T_1$) containing no term of this subsequence. So every nonpole orbit is infinite.

Next we use (2) to show that every nonpole point is isolated. For $k\ge0$ set
\[
N_k=h^{-k}(U_-),\qquad S_k=h^{k}(U_+),\qquad K_k=X\setminus(N_k\cup S_k).
\]
The set $K_k$ is closed, hence compact, and contains no pole. Since $N_k$ and $S_k$ are open neighborhoods of $p_-$ and $p_+$, each nonpole orbit has $h^{j}(x)\in S_k$ for all large $j$ and $h^{-j}(x)\in N_k$ for all large $j$; as the orbit is infinite, it meets $K_k$ in a finite set. There are finitely many nonpole orbits, so $K_k$ is finite. Now let $x$ be a nonpole point. By Proposition~\ref{prop:NS-closures} the intersections $\bigcap_{k}\overline{N_k}$ and $\bigcap_{k}\overline{S_k}$ are $\{p_-\}$ and $\{p_+\}$, and both families decrease with $k$; hence there is $k$ with $x\notin\overline{N_k}\cup\overline{S_k}$. The open set $O=X\setminus(\overline{N_k}\cup\overline{S_k})$ contains $x$ and is contained in $K_k$. Since $X$ is $T_1$, the finite set $K_k\setminus\{x\}$ is closed, and therefore $\{x\}=O\setminus(K_k\setminus\{x\})$ is open.

With this we can see that $X$ is Hausdorff. Two distinct nonpole points have disjoint singleton neighborhoods; a nonpole point $x$ and a pole are separated by $\{x\}$ and $X\setminus\{x\}$; and the poles are separated by the open sets $h^{-1}(U_-)\ni p_-$ and $U_+\ni p_+$, which are disjoint by condition (3) of Definition~\ref{def:NS}.

It remains to build the conjugacy. Let $\nu$ be the number of nonpole orbits of $h$. If $\nu=0$, then $X=\{p_-,p_+\}$ is discrete and (3) holds trivially. If $\nu\ge1$, choose a point $x_i$ in each nonpole orbit and define $\Phi\colon Y_\nu\to X$ by
\[
\Phi(q_\pm)=p_\pm,\qquad \Phi(y_{i,j})=h^j(x_i).
\]
Since the nonpole orbits are infinite and pairwise disjoint, $\Phi$ is a bijection, and clearly $\Phi\circ\tau_\nu=h\circ\Phi$. The map $\Phi$ is continuous at the points $y_{i,j}$, which are isolated in $Y_\nu$. To check continuity at $q_+$, let $V$ be an open neighborhood of $p_+$. For each $i$ there is $J_i$ such that $h^j(x_i)\in V$ for all $j\ge J_i$, and with $J=\max_iJ_i$ the set $\{q_+\}\cup\{y_{i,j}:1\le i\le\nu,\ j\ge J\}$ is a neighborhood of $q_+$ mapped into $V$. Continuity at $q_-$ is analogous. Since $Y_\nu$ is compact and $X$ is Hausdorff, $\Phi$ is a homeomorphism, and hence a conjugacy. This proves (3).

$(3\to 1)$. To prove that (3) implies (1), notice that refinement expansivity is invariant under conjugacy, so it is enough to show that each model $(Y_\nu,\tau_\nu)$ is refinement expansive. Consider the finite clopen partition
\[
\mathcal P_\nu=\{P_-,P_+\}\cup\{\{y_{i,0}\}:1\le i\le\nu\},
\]
where $P_-=\{q_-\}\cup\{y_{i,j}:j<0\}$ and $P_+=\{q_+\}\cup\{y_{i,j}:j>0\}$. For $r\ge0$, the nonempty members of $\bigvee_{k=-r}^{r}\tau_\nu^{-k}(\mathcal P_\nu)$ are the singletons $\{y_{i,j}\}$ with $|j|\le r$ and the two tails
\[
\{q_-\}\cup\{y_{i,j}:j<-r\},\qquad \{q_+\}\cup\{y_{i,j}:j>r\}.
\]
Given a finite open cover $\mathcal V$ of $Y_\nu$, choose members of $\mathcal V$ containing $q_-$ and $q_+$. Since $y_{i,j}\to q_\pm$ as $j\to\pm\infty$ for each of the finitely many values of $i$, both tails are contained in these members as long as $r$ is large enough; the remaining members of the join are singletons, which are contained in some member of $\mathcal V$. Thus the join refines $\mathcal V$, which proves that $\tau_\nu$ is refinement expansive and completes the proof of the equivalences.

Finally, we prove the last assertions. When (1)--(3) hold, $h$ is conjugate to $(Y_\nu,\tau_\nu)$, and the number of nonpole orbits is a conjugacy invariant, so $\nu$ is the number of nonpole orbits and is uniquely determined by $h$. The space $Y_\nu$ is a subset of $\R^2$, hence metrizable; it is countable, it is finite exactly when $\nu=0$, it has exactly $\nu+2$ orbits, and all its points other than $q_\pm$ are isolated. All these properties are preserved by the conjugacy, so they hold for $X$.
\end{proof}

\begin{remark}
In the compact metric setting, the fact that a space admitting an expansive north-south homeomorphism is countable can be derived from \cite{Williams}.
\end{remark}

\subsection{The compact metric case}
In this section we show that on compact metric spaces pointwise north--south
dynamics is equivalent to the existence of an
NS structure.
We prove this equivalence below and use it to
characterize expansivity in terms of the number
of nonfixed orbits.

We first recall a well-known trapping-neighborhood
lemma.
For related constructions see
\cite{Milnor85} and the proof of
\cite[Theorem~3.4]{BV}.
The latter uses the same cyclic construction
in the more general setting of iterated function
systems.
We include a proof for the reader's convenience.

\begin{lemma}
	\label{lem:trapping-neighborhood}
	Let $h\colon X\to X$ be a homeomorphism of a compact
	metric space, and let $V,O\subset X$ be open.
	Suppose that, for some integer $m\geq1$,
\begin{equation}
	\label{eq:trapping-hypotheses}
	h^m(\overline V)\subset V,
	\qquad
	\bigcup_{j=0}^{m-1}h^j(\overline V)\subset O.
\end{equation}
	Then there exists an open set $W\supset V$ such that
	\[
	\overline W\subset O,
	\qquad
	h(\overline W)\subset W.
	\]
\end{lemma}

\begin{proof}
	We construct open sets $V_1,\ldots,V_m$, with
	$V_m=V$, whose closures are contained in $O$
	and satisfy the cyclic inclusions
	\[
	h(\overline{V_j})\subset V_{j+1},
	\quad \mbox{ for } 1\leq j<m,
	\qquad
	h(\overline{V_m})\subset V_1.
	\]
	Their union will be the required set $W$.
	
	If $m=1$, take $V_1=V$.
	The required properties follow directly from
	the hypotheses.
	
	Suppose that $m\geq2$ and set $V_m=V$.
	The second inclusion in \eqref{eq:trapping-hypotheses}
	gives $\overline{V_m}=\overline V\subset O$.
	We choose $V_{m-1},\ldots,V_1$ recursively so that
	\[
	h^j(\overline V)\subset V_j,
	\qquad
	\overline{V_j}
	\subset h^{-1}(V_{j+1})\cap O
	\quad \mbox{ for } 1\leq j<m.
	\]
	To justify these choices, suppose that $V_{j+1}$
	has already been chosen and that
	$h^{j+1}(\overline V)\subset V_{j+1}$.
For the first step, $j=m-1$, this is precisely
the first inclusion in \eqref{eq:trapping-hypotheses},
since $V_m=V$.
	Taking preimages gives
	$h^j(\overline V)\subset h^{-1}(V_{j+1})$.
	The second inclusion in \eqref{eq:trapping-hypotheses}
	also gives $h^j(\overline V)\subset O$.
	Thus the compact set $h^j(\overline V)$ is
	contained in the open set
	$h^{-1}(V_{j+1})\cap O$.
	By regularity and compactness, we can choose
	an open set $V_j$ such that
	\[
	h^j(\overline V)
	\subset V_j
	\subset\overline{V_j}
	\subset h^{-1}(V_{j+1})\cap O.
	\]
	This completes the recursive construction.
	
	For $1\leq j<m$, these choices give
	$h(\overline{V_j})\subset V_{j+1}$.
	The cycle closes because
	$h(\overline{V_m}) =h(\overline V)\subset V_1$.
	Moreover, $\overline{V_j}\subset O$
	for every $1\leq j\leq m$.
	
	Finally, set
	$W=\bigcup_{j=1}^{m}V_j$.
	This set is open and contains $V_m=V$.
	Since the union is finite,
	\[
	\overline W
	=\bigcup_{j=1}^{m}\overline{V_j}
	\subset O.
	\]
	The cyclic inclusions imply
	\[
	h(\overline W)
	=\bigcup_{j=1}^{m}h(\overline{V_j})
	\subset\bigcup_{j=1}^{m}V_j
	=W.\qedhere
	\]
\end{proof}

\begin{theorem}
	\label{thm:metric-classification}
	For a homeomorphism of a compact metric space,
	pointwise north--south dynamics is equivalent to
	the existence of an NS structure with the same poles.
\end{theorem}

\begin{proof}
	An NS structure implies pointwise north--south
	dynamics by Proposition~\ref{prop:NS-closures}.
	
	For the converse, suppose that $h$ has pointwise
	north--south dynamics.
	Choose an open neighborhood $V$ of $p_+$ with
	$p_-\notin\overline V$.
	By \cite[Lemmas~5 and~6]{HK53}, there exists
	$m\geq1$ such that
	\[
	h^m(\overline V)\subset V.
	\]
	Since $p_-$ is fixed and $p_-\notin\overline V$,
	\[
	\bigcup_{j=0}^{m-1}h^j(\overline V)
	\subset X\setminus\{p_-\}.
	\]
	Applying Lemma~\ref{lem:trapping-neighborhood}
	with $O=X\setminus\{p_-\}$, we obtain an open
	neighborhood $W$ of $p_+$ such that
	\[
	p_-\notin\overline W,
	\qquad
	h(\overline W)\subset W.
	\]
	Set
	\[
	U_-=X\setminus\overline W,
	\qquad
	U_+=h^{-1}(W).
	\]
	
	Since $\overline W\subset h^{-1}(W)$, these open
	sets cover $X$ and contain the respective poles.
	Furthermore	$U_-\cap h(U_+)=\varnothing$.
If
\[
x\in\bigcap_{j\geq0}h^{-j}(U_-),
\]
then $h^j(x)\in U_-=X\setminus\overline W$
for every $j\geq0$.
If $x\neq p_-$, however, the convergence
$h^j(x)\to p_+\in W$ implies that
$h^j(x)\in W$ for all sufficiently large $j$,
a contradiction.
	If
	\[
	x\in\bigcap_{j\geq0}h^j(U_+),
	\]
	then $h^{-j}(x)\in U_+$ for every $j\geq0$.
Since
$p_-\notin\overline{U_+}=h^{-1}(\overline W)$,
the convergence $h^{-j}(x)\to p_-$ would be
impossible unless $x=p_+$.
	Therefore, $(p_-,p_+, U_-,U_+)$ is an NS structure for $h$.
\end{proof}
In the next example we show that the equivalence between pointwise north--south
dynamics and the existence of an NS structure
does not extend to arbitrary compact $T_1$ spaces.

\begin{example}
\label{exa:pointwise-NS-T1}
Let
	$X=\Z\sqcup\{p_-,p_+\}$
	with the cofinite topology, and define
	$h\colon X\to X$ by
	\[
	h(j)=j+1\quad \mbox{ for }j\in\Z,
	\qquad
	h(p_-)=p_-,
	\qquad
	h(p_+)=p_+.
	\]
	The space $X$ is compact and $T_1$, and $h$ is
	a homeomorphism with exactly two fixed points.
	For every $j\in\Z$,
	\[
	h^n(j)\longrightarrow p_+,
	\qquad
	h^{-n}(j)\longrightarrow p_-
	\qquad \mbox{ as }n\to+\infty,
	\]
	since both sequences eventually avoid every finite
	subset of $X$.
	Together with the fixed-point identities, this gives
	the pointwise north--south convergence conditions.
	Nevertheless, $h$ admits no NS structure because
	any two nonempty open subsets of $X$ intersect,
	so no open neighborhoods $U_-,U_+$ of the poles
	can satisfy
	$h^{-1}(U_-)\cap U_+=\varnothing$.
	Thus the neighborhood formulation imposes a
	separation condition that pointwise convergence
	alone does not provide in the compact $T_1$ setting.
\end{example}

\begin{corollary}
\label{cor:metric-classification}
Let $h\colon X\to X$ be a homeomorphism of a compact metric space with pointwise
north--south dynamics. Then $h$ is expansive if and only if it has finitely many
nonfixed orbits. In this case, its conjugacy class is determined by the number
of orbits.
\end{corollary}

\begin{proof}
By Theorem~\ref{thm:metric-classification}, $h$ has an NS structure. The statement is
therefore Theorem~\ref{thm:NS-structure}, applied to $h$.
\end{proof}

\section{North--south automorphisms of commutative rings}
\label{sec:algebraic-NS}

Throughout this section, rings are commutative with identity.
For the maximal spectrum $X=\Max(R)$, endowed with the
Zariski topology, write
\[
V(I)=\{M\in X:I\subset M\},\qquad D(I)=X\setminus V(I).
\]
The sets $V(I)$ are the closed subsets of $X$,
while the sets $D(I)$ are its open subsets.
Thus ideals will be used to describe open neighborhoods
through the corresponding sets $D(I)$.

Two contravariant constructions connect the
topological and algebraic settings of this paper.
A commutative ring $R$ determines its maximal
spectrum $\Max(R)$ with the Zariski topology,
and an automorphism $\alpha\colon R\to R$
induces the homeomorphism
\[
h_\alpha\colon\Max(R)\to\Max(R),
\qquad h_\alpha(M)=\alpha^{-1}(M).
\]
Conversely, a compact Hausdorff space $X$
determines the ring $C(X)$ of continuous
real-valued functions, and a homeomorphism
$h\colon X\to X$ induces the automorphism
\[
\alpha_h\colon C(X)\to C(X),
\qquad \alpha_h(f)=f\circ h.
\]
These constructions recover the original
topological system: the natural homeomorphism
\[
\Phi\colon X\to\Max(C(X)),
\qquad
\Phi(x)=M_x=\{f\in C(X):f(x)=0\},
\]
satisfies $\Phi\circ h=h_{\alpha_h}\circ\Phi$.
Indeed,
$h_{\alpha_h}(M_x)=\alpha_h^{-1}(M_x)=M_{h(x)}$.
Thus passing from $(X,h)$ to $(C(X),\alpha_h)$
and then to its maximal spectrum $(\Max(C(X)), h_{\alpha_h})$ recovers
$(X,h)$ up to conjugacy.
The reverse composition does not in general recover
$(R,\alpha)$, even when $\Max(R)$ is Hausdorff:
the maximal spectrum does not retain all the
algebraic information of the ring.

\subsection{Generators and the maximal spectrum}

We recall the definition of algebraic expansivity and
the elementary properties of the maximal spectrum
that will be used to transfer north--south structures.

\begin{definition}[\cite{AH}]
	A family $\mathcal I$ of ideals of $R$ is a
	\emph{generator} if
	\[
	\sum_{I\in\mathcal I}I=R.
	\]
    A subfamily of a generator that is still a generator will be called \emph{subgenerator}.
    
	For families of ideals, write
	$\mathcal I\prec\mathcal J$ if every member of
	$\mathcal I$ is contained in some member of
	$\mathcal J$, and define
	\[
	\mathcal I\mathcal J
	=
	\{IJ:I\in\mathcal I,\ J\in\mathcal J\},
	\qquad
	\alpha^i(\mathcal I)
	=
	\{\alpha^i(I):I\in\mathcal I\}.
	\]
	An automorphism $\alpha\colon R\to R$ is
	\emph{expansive} if some generator
	$\mathcal I$ satisfies the following condition:
	for every generator $\mathcal J$, there
	exists $r\geq0$ such that
	\[
	\prod_{i=-r}^{r}\alpha^i(\mathcal I)
	\prec\mathcal J.
	\]
	Such a family $\mathcal I$ is an
	\emph{expansivity generator}.
\end{definition}

\begin{remark}\label{rem:fg} We state some properties about finite generators:	
\begin{enumerate}
\item A product of generators is a generator, by distributivity. Every generator
	contains a finite subgenerator: an expression
	of $1$ as a sum of elements of its members involves
	only finitely many ideals.
	
    \item If $\mathcal I_0\subset\mathcal I$ is a
	subgenerator and $\mathcal I$ is an expansivity
	subgenerator, then so is $\mathcal I_0$.
	Indeed, for every $r\geq0$,
	\[
	\prod_{i=-r}^{r}\alpha^i(\mathcal I_0)
	\subset
	\prod_{i=-r}^{r}\alpha^i(\mathcal I),
	\]
	so any refinement satisfied by the latter family
	is also satisfied by the former.
	Thus expansivity generators may always
	be chosen finite.
    \end{enumerate}
\end{remark}

\begin{remark}The spectral dictionary is as follows:
\begin{enumerate}
\item	Sums and products of ideals correspond to unions
	and intersections of open subsets:
	\[
	D(I+J)=D(I)\cup D(J),
	\qquad
	D(IJ)=D(I)\cap D(J).
	\]
	The second identity uses primality of maximal ideals.
	\item Every open subset of $\Max(R)$ has the form 
	\[
D(I)=	\bigcup_{f\in I} D(f).
	\]
\item The following statements are equivalent:
\begin{itemize}
\item[(i)] $\{D(I):I\in\mathcal I\}\text{ covers }\Max(R)$, 
\item[(ii)] $\sum_{I\in\mathcal I}I=R$.
\end{itemize}
Indeed, failure of either condition means that some
	maximal ideal contains every member of $\mathcal I$.
	
\item Together with Remark \ref{rem:fg}, the previous equivalence
	shows that $\Max(R)$ is compact.
	It is also $T_1$, since
	$V(M)=\{M\}$
	for every maximal ideal $M$.
	These are precisely the ambient topological
	hypotheses of Theorem~\ref{thm:NS-structure}.
    \item Given an automorphism $\alpha:R\to R$, the corresponding homeomorphisms \[
h_\alpha\colon\Max(R)\to\Max(R),\qquad
h_\alpha(M)=\alpha^{-1}(M),
\]
is such that $h_{\alpha^{-1}}=(h_\alpha)^{-1}$.
In particular,
\begin{equation}
\label{eq:induced-opens}
h_\alpha(D(I))=D(\alpha^{-1}(I)).
\end{equation}
Indeed, for every maximal ideal $M$,
\[
M\in h_\alpha(D(I))
\quad\Longleftrightarrow\quad
I\not\subset\alpha(M)
\quad\Longleftrightarrow\quad
\alpha^{-1}(I)\not\subset M.
\]
Thus images of open subsets under $h_\alpha$ correspond
to images of ideals under $\alpha^{-1}$.
\end{enumerate}
\end{remark}

\subsection{The algebraic NS structure}
To describe north--south behavior algebraically,
we use two ideals to represent neighborhoods of
the poles. Their iterates encode the direction
of the dynamics, while an annihilation condition
provides the required separation.

\begin{definition}
	\label{def:algebraic-NS}
	Let $\alpha\colon R\to R$ be an automorphism.
	An \emph{algebraic NS structure}
	for $\alpha$ is a quadruple $(M_-,M_+,N,S)$,
	where $M_-,M_+$ are distinct maximal ideals of $R$
	and $N,S$ are ideals of $R$, such that:
	\begin{enumerate}
		\item $N+S=R$;
		\item $M_+$ and $M_-$ are the unique maximal ideal containing
		\[
		\bigcup_{i\in\Z}\alpha^{-i}(N)\qquad\text{ and }\qquad
		\bigcup_{i\in\Z}\alpha^{-i}(S),
		\]
        respectively;
		\item $N\alpha^{-1}(S)=0$.
	\end{enumerate}
	The maximal ideals $M_-,M_+$ are called the
	\emph{poles} of the structure.
	
\end{definition}
\begin{remark}
\label{rem:algNS-inclusions}
If $N+S=R$ and $N\alpha^{-1}(S)=0$, then 
$\alpha^{-1}(S)\subset S$ and
$N\subset\alpha^{-1}(N)$. Indeed, write $1=n+s$ with $n\in N$, $s\in S$; for
$t\in\alpha^{-1}(S)$ we get $t=tn+ts=ts\in S$, since $tn\in\alpha^{-1}(S)N=0$. The other inclusion is proved similarly.
\end{remark}
To keep track of the iterates of the two ideals, write
\[
N_i=\alpha^{-i}(N),\qquad S_i=\alpha^{-i}(S)
\qquad \mbox { for all } i\in\Z.
\]
These conditions give two families
of ideals satisfying
\begin{equation}
	\label{eq:NS-ideal-chains}
	N_i+S_i=R,\qquad N_i\subset N_{i+1},\qquad
	S_{i+1}\subset S_i.
\end{equation}
The annihilation condition also extends to
\begin{equation}
	\label{eq:NS-ideal-annihilation}
	N_iS_j=0\qquad \mbox { for }i<j.
\end{equation}
Indeed,
$N_iS_{i+1}=\alpha^{-i}(N\alpha^{-1}(S))=0$,
and $S_j\subset S_{i+1}$ whenever $j>i$.

\begin{proposition}
\label{prop:NS-transfer}
An algebraic NS structure induces an NS structure for $h_\alpha$ on $\Max(R)$, with poles $M_-,M_+$ and corresponding neighborhoods
\[
U_-=D(N),\qquad U_+=D(S).
\]
\end{proposition}

\begin{proof}
The ideals
\[
L_N=\bigcup_{i\in\Z}N_i,\qquad L_S=\bigcup_{i\in\Z}S_i
\]
are $\alpha$-invariant. Uniqueness of their containing maximal ideals gives
$\alpha(M_+)=M_+$, $\alpha(M_-)=M_-$.
Since $S\subset M_-$ and $N+S=R$, we have $M_-\in D(N)$; similarly, $M_+\in D(S)$.

The spectral dictionary gives
$U_-\cup U_+=\Max (R)$.
It also gives
\[
U_-\cap h_\alpha(U_+)=D(N\alpha^{-1}(S))=\varnothing,
\]
which is equivalent to the required separation condition.

It remains to verify the intersections. For every $k\geq0$, the relations
\[
N_k\subset M_+,\qquad N_k+S_k=R
\]
imply $M_+\in D(S_k)$. Now, suppose
$M\in\bigcap_{k\geq0}D(S_k)$.
For any $i\in\Z$, choose $k\geq0$ with $k>i$. Then
$N_iS_k=0\subset M, S_k\not\subset M$.
Primality of $M$ gives $N_i\subset M$. Thus $L_N\subset M$, so $M=M_+$. The reasoning for the other pole is analogous. Using \eqref{eq:induced-opens}, these equalities become
\[
\bigcap_{k\geq0}h_\alpha^k(U_+)=\{M_+\},\qquad
\bigcap_{k\geq0}h_\alpha^{-k}(U_-)=\{M_-\}
\]
and we are done.
\end{proof}

Next result shows that, under algebraic expansivity, an NS structure forces the maximal spectrum to be a compact metric model with only
finitely many nonfixed orbits.
\begin{corollary}
	\label{cor:algebraic-NS-structure}
	Let $\alpha:R\to R$ be an expansive automorphism with an algebraic NS structure. Then $\Max(R)$ is metrizable and countable. Every maximal ideal other than $M_-,M_+$ is an isolated point of the maximal spectrum, and these ideals form finitely many orbits under
	$h_\alpha$.
	The induced system is conjugate to one of the models in Example \ref{def:NS-models}.
\end{corollary}

\begin{proof}
	On the one hand, by \cite[Propositions~4.2 and~4.4]{AH}, algebraic expansivity of $\alpha$ implies refinement expansivity of $h_\alpha$ on $\Max(R)$ which is compact and $T_1$. On the other hand, Proposition~\ref{prop:NS-transfer} supplies an NS structure to $h_\alpha$. The conclusions follow from Theorem~\ref{thm:NS-structure}.
\end{proof}

The next proposition shows that topological NS structures on compact Hausdorff spaces
give rise to algebraic NS structures on rings of
continuous functions $C(X)$.
Then, we apply
it to the NS models.

\begin{proposition}
	\label{prop:NS-continuous-functions}
	Let $h\colon X\to X$ be a homeomorphism of a compact
	Hausdorff space.
	If $(p_-,p_+,U_-,U_+)$ is an NS structure for $h$,
	then the automorphism
	\[
	\alpha_h\colon C(X)\to C(X),
	\qquad
	\alpha_h(f)=f\circ h,
	\]
	has an algebraic NS structure $(M_-,M_+,N,S)$, where
	\[
	M_\pm=\{f\in C(X):f(p_\pm)=0\},
	\]
	and
	\[
	N=\{f\in C(X):f|_{X\setminus U_-}=0\},
	\qquad
	S=\{f\in C(X):f|_{X\setminus U_+}=0\}.
	\]
Moreover, the natural homeomorphism
$\Phi\colon X\to\Max(C(X))$, $\Phi(x)=M_x$,
conjugates $h$ to $h_{\alpha_h}$.
\end{proposition}

\begin{proof}
	For an open set $U\subset X$, put
	\[
	I(U)=\{f\in C(X):f|_{X\setminus U}=0\}.
	\]
	Then
	$\alpha_h^{-1}(I(U))=I(h(U))$.
	Since $U_-\cup U_+=X$, a partition of unity
	subordinate to this cover gives $N+S=C(X)$.
	The inclusions $U_-\subset h(U_-)$ and
	$h(U_+)\subset U_+$ (Remark~\ref{rem:NS-inclusions}) give
	\[
	N\subset\alpha_h^{-1}(N),
	\qquad
	\alpha_h^{-1}(S)\subset S.
	\]
	Also, $U_-\cap h(U_+)=\varnothing$ implies
	$N\alpha_h^{-1}(S)=0$.
	
	Every maximal ideal of $C(X)$ has the form
	\[
	M_x=\{f\in C(X):f(x)=0\},\mbox{ for }x\in X.
	\]
	By normality of $X$, for every open set $U$,
	\[
	I(U)\subset M_x
	\quad\Longleftrightarrow\quad
	x\notin U.
	\]
	The NS conditions give
	\[
	\bigcup_{i\in\Z}h^i(U_-)=X\setminus\{p_+\},
	\qquad
	\bigcup_{i\in\Z}h^i(U_+)=X\setminus\{p_-\}.
	\]
	Consequently, $M_+$ is the unique maximal ideal
	containing $\bigcup_{i\in\Z}\alpha_h^{-i}(N)$,
	and $M_-$ is the unique maximal ideal containing
	$\bigcup_{i\in\Z}\alpha_h^{-i}(S)$.
	Thus $(M_-,M_+,N,S)$ is an algebraic NS structure
	for $\alpha_h$.
	\end{proof}

\begin{remark}
	For every $\nu\geq0$, the automorphism
	\[
	\alpha_{\tau_\nu}\colon C(Y_\nu)\to C(Y_\nu),
	\qquad
	\alpha_{\tau_\nu}(f)=f\circ\tau_\nu,
	\]
	is algebraically expansive and has an algebraic
	NS structure.
	Its induced homeomorphism on the maximal spectrum
	is conjugate to $(Y_\nu,\tau_\nu)$.
\end{remark}

\section{Sequence ring constructions for north-south dynamics}
\label{sec:counterexample}

Eventually constant bisequences on a given ring $A$ provide a natural
algebraic model for north--south dynamics: the two eventual values represent
the poles. 
When the ring $A$ is semilocal (\emph{i.e.} it has finitely many maximal ideals, let's say $\nu$) the dynamics induced by the shift on $\Max(R)$ is conjugate to an NS model with $\nu$ nonpole orbits. 
When the ring $A$ is local or a finite product of local rings,
the resulting shift is algebraically expansive and models the topological
situation of one or finitely many orbits, respectively. A suitable choice of a
ring (neither local nor a finite product of local rings) yields the same type of
expansive dynamics on the maximal spectrum without algebraic expansivity.
This section develops these ideas.

Let $A$ be a nonzero commutative ring and $B$ a local subring of $A$ with
$1_A\in B$. Let $\mathfrak b$ denote the maximal ideal of $B$.

\begin{definition}[Eventually constant bisequences]
\label{def:NS-local-coefficients}
A bisequence $f\colon \Z\to A$ is \emph{eventually $B$-constant} if there are
$b_-,b_+\in B$ and $j_0\geq 0$ such that $f(j)=b_+$ and $f(-j)=b_-$ for all
$j>j_0$. Define the ring 
\[
R=\{f\colon\Z\to A :f\text{ is eventually $B$-constant}\}
\]
with componentwise operations.
\end{definition}

The eventual values define maps
$\varepsilon_\pm\colon R\to B$, $\varepsilon_\pm(f)=b_\pm$.
Set $M_\pm=\varepsilon_\pm^{-1}(\mathfrak b)$ and, for each $j\in\Z$, let
$\pi_j\colon R\to A$ be given by $\pi_j(f)=f(j)$.

For $j\in\Z$ let $e_j\in R$ be the function equal to $1_A$ at $j$ and to $0$
elsewhere, and let $F=\sum_{j\in\Z}e_jR$ be the ideal of finitely supported
functions. For $m\in\Z$ let $e_{>m},e_{<m}\in R$ be the functions equal to
$1_A$ for $j>m$ (respectively $j<m$) and to $0$ otherwise. All these are
idempotents of $R$. Put $e_-=e_{<0}$ and $e_+=e_{>0}$; their endpoint values
are $(1,0)$ and $(0,1)$ in $B\times B$, respectively, and $e_-e_+=0$.

\begin{proposition} The spectrum of $R$ is
\label{prop:EspectroDeR}
\[
\Max(R)=
\{M_-,M_+\}
\cup
\{\pi_{j}^{-1}(\mathfrak a):
j\in\Z,\ \mathfrak a \mbox{ is maximal in } A\}.
\]
For $f\in R$, let $b_-,b_+\in B$ be its eventual values. The basic open sets
are
\[
D(f)=
\left\{
\begin{array}{ll}
\{\pi_j^{-1}(\mathfrak a):
j\in\Z,\ \mathfrak a\in\Max(A),\ f(j)\notin\mathfrak a\}
& \mbox{if } b_-\in\mathfrak b,\ b_+\in\mathfrak b,\\[3pt]
\{\pi_j^{-1}(\mathfrak a):
j\in\Z,\ \mathfrak a\in\Max(A),\ f(j)\notin\mathfrak a\}\cup\{M_+\}
& \mbox{if } b_-\in\mathfrak b,\ b_+\notin\mathfrak b,\\[3pt]
\{\pi_j^{-1}(\mathfrak a):
j\in\Z,\ \mathfrak a\in\Max(A),\ f(j)\notin\mathfrak a\}\cup\{M_-\}
& \mbox{if } b_-\notin\mathfrak b,\ b_+\in\mathfrak b,\\[3pt]
\{\pi_j^{-1}(\mathfrak a):
j\in\Z,\ \mathfrak a\in\Max(A),\ f(j)\notin\mathfrak a\}\cup\{M_-,M_+\}
& \mbox{if } b_-\notin\mathfrak b,\ b_+\notin\mathfrak b.
\end{array}
\right.
\]
In particular, every neighborhood of $M_+$ contains all coordinate maximal
ideals $\pi_j^{-1}(\mathfrak a)$ with $j$ sufficiently large, and an analogous result holds for $M_-$.
\end{proposition}

\begin{proof}
Let $M$ be a maximal ideal of $R$. Since $e_j(1-e_j)=0$, for each $j$ either
$e_j\in M$ or $1-e_j\in M$.

\emph{Case 1: $e_j\notin M$ for some $j$.} Then $1-e_j\in M$. The map $\pi_j$
is surjective with kernel $(1-e_j)R$, so $R/(1-e_j)R\cong A$ and
$M=\pi_j^{-1}(\mathfrak a)$ for a maximal ideal $\mathfrak a$ of $A$.

\emph{Case 2: $e_j\in M$ for all $j$.} Then $F\subseteq M$. The map
$(\varepsilon_-,\varepsilon_+)\colon R\to B\times B$ is surjective with kernel
$F$, so $R/F\cong B\times B$. The maximal ideals of $B\times B$ are
$\mathfrak b\times B$ and $B\times\mathfrak b$, whose preimages are $M_-$ and
$M_+$.

The listed ideals are maximal and pairwise distinct. Finally, $M\in D(f)$ if
and only if $f\notin M$, which for $M=\pi_j^{-1}(\mathfrak a)$ means
$f(j)\notin\mathfrak a$, and for $M=M_\pm$ means $b_\pm\notin\mathfrak b$.
If $M_+\in D(f)$, then $b_+$ is a unit of $B$, hence of $A$, so $\pi_j(f)\not \in \mathfrak{a}$ for any maximal ideal $\mathfrak{a}$ in $A$, that is $\pi_j^{-1}(\mathfrak a)\in D(f)$ for every $\mathfrak{a}$ and $j$ sufficiently large. The case
of $M_-$ is symmetric.
\end{proof}

\begin{proposition}
\label{prop:NSstSeqR}
The usual shift
\[
\alpha\colon R\to R,\qquad \alpha(f)(j)=f(j+1),
\]
has an algebraic NS structure.
\end{proposition}

\begin{proof}
The maps $\varepsilon_\pm\colon R\to B$ and $\pi_j\colon R\to A$ are
surjective. Set
\[
N=\{f\in R: f(j)=0,\ \forall j\geq0\},
\qquad
S=\{f\in R: f(j)=0,\ \forall j<0\}.
\]
Clearly $N+S=R$, $N\subset\alpha^{-1}(N)$, $\alpha^{-1}(S)\subset S$ and
$N\,\alpha^{-1}(S)=0$. Moreover,
\[
\bigcup_{n\in\Z}\alpha^{-n}(N)=\ker\varepsilon_+,
\qquad
\bigcup_{n\in\Z}\alpha^{-n}(S)=\ker\varepsilon_-.
\]
Since $R/\ker\varepsilon_-$ is isomorphic to the local ring $B$, $M_-$ is the
unique maximal ideal containing $\ker\varepsilon_-$, as needed. The argument
for $M_+$ is similar.
\end{proof}

\begin{proposition}
\label{prop:conjugacy-NS}
Let $R$ be the ring of Definition~\ref{def:NS-local-coefficients} and let $\alpha$ be the
shift. The following are equivalent:
\begin{enumerate}
\item $h_\alpha$ is refinement expansive;
\item $\Max(A)$ is finite;
\item $(\Max(R),h_\alpha)$ is conjugate to $(Y_\nu,\tau_\nu)$ for some $\nu\ge0$.
\end{enumerate}
In this case $\nu=|\Max(A)|$. In particular, if $\alpha$ is algebraically expansive,
then $\Max(A)$ is finite.
\end{proposition}

\begin{proof}
For a maximal ideal $\mathfrak a$ of $A$ and $j\in\Z$, put
$x_{\mathfrak a,j}=\pi_j^{-1}(\mathfrak a)$. By Proposition~\ref{prop:EspectroDeR}, the
maximal spectrum of $R$ consists of the two ideals $M_\pm$ together with these ideals
$x_{\mathfrak a,j}$, which are pairwise distinct. Since $\alpha(f)(j)=f(j+1)$, we have
\[
h_\alpha(x_{\mathfrak a,j})=\alpha^{-1}\bigl(\pi_j^{-1}(\mathfrak a)\bigr)
=\{f: f(j+1)\in\mathfrak a\}=x_{\mathfrak a,j+1},
\]
while $h_\alpha(M_\pm)=M_\pm$ because $\varepsilon_\pm\circ\alpha=\varepsilon_\pm$. Hence
the nonpole orbits of $h_\alpha$ are exactly the pairwise disjoint sets
$\{x_{\mathfrak a,j}:j\in\Z\}$, one for each $\mathfrak a\in\Max(A)$, and the number
of nonpole orbits equals $|\Max(A)|$.

Now $\Max(R)$ is compact and $T_1$, and by Propositions~\ref{prop:NSstSeqR}
and~\ref{prop:NS-transfer} the homeomorphism $h_\alpha$ has an NS structure. We can
therefore apply Theorem~\ref{thm:NS-structure}: it says that (1) and (3) are equivalent
to $h_\alpha$ having finitely many orbits, which, by the previous paragraph, happens
if and only if $\Max(A)$ is finite. The same theorem identifies $\nu$ with the number
of nonpole orbits, that is, with $|\Max(A)|$. The last assertion follows from
\cite[Propositions~4.2 and~4.4]{AH}, since algebraic expansivity of $\alpha$ implies
refinement expansivity of $h_\alpha$.
\end{proof}

So far we have a family of automorphisms, namely the shifts on the rings $R$ built
from $A$ with $\Max(A)$ finite, each of which has an algebraic NS structure and
induces on the maximal spectrum a refinement expansive homeomorphism, conjugate to
one of the models $(Y_\nu,\tau_\nu)$. In the following subsections we show that this
family contains both algebraically expansive automorphisms
(Proposition~\ref{prop:finite-locals}) and algebraically non-expansive ones
(Proposition~\ref{prop:not-alg-expansive}).
\subsection{Algebraically expansive examples with NS structure}

For the next result suppose $A=A_1\times\cdots\times A_\nu$ with each $A_i$ a
local ring. For $1\le i\le\nu$ and $j\in\Z$, let $e_{i,j}\in R$ be the
function
\[
e_{i,j}(k)=
\begin{cases}
(0,\dots,0,\underbrace{1_{A_i}}_{i},0,\dots,0), & k=j,\\[2pt]
0, & k\neq j.
\end{cases}
\]
For $1\le i\le\nu$, let $\mathrm{pr}_i\colon A\to A_i$ be the canonical projection.

The expansivity generator in the proof below is inspired by the expansivity cover for the NS models in the proof of Theorem~\ref{thm:NS-structure}.
\begin{proposition}
\label{prop:finite-locals}
If $A$ is a product of finitely many local rings, then $\alpha$ is
algebraically expansive and has an algebraic NS structure.
\end{proposition}

\begin{proof}
The shift has an algebraic NS structure by
Proposition~\ref{prop:NSstSeqR}. Since $\Max(A)$ has exactly $\nu$ points,
Proposition~\ref{prop:conjugacy-NS} gives
$(\Max(R),h_\alpha)\cong(Y_\nu,\tau_\nu)$. It remains to prove algebraic
expansivity.

We have $e_-+e_++\sum_{i=1}^{\nu}e_{i,0}=1$, so
\[
\mathcal I=\{e_-R,\ e_+R\}\cup\{e_{i,0}R:1\le i\le\nu\}
\]
is a generator. We have $\alpha^k(e_-)=e_{<-k}$, $\alpha^k(e_+)=e_{>-k}$,
$\alpha^k(e_{i,0})=e_{i,-k}$. 
Hence we get that every nonzero ideal in
$\prod_{k=-r}^{r}\alpha^k(\mathcal I)$ is either $e_{i,j}R$ with $|j|\le r$,
or $e_{<-r}R$, or $e_{>r}R$ (notice that $k$ takes every value in $[-r,r]$).

Let $\{J_1,\dots,J_m\}$ be a generator and choose $f_\ell\in J_\ell$
with $\sum_\ell f_\ell=1$.
We have $\sum_\ell\varepsilon_+(f_\ell)=1$ in the local
ring $B$, so there is an index $\ell_+$ with $\varepsilon_+(f_{\ell_+})$ a
unit of $B$. Hence there is $m_+$ such that $f_{\ell_+}(j)$ is a unit of $A$
for $j>m_+$. Let $g\in R$ be the function equal to $f_{\ell_+}(j)^{-1}$ for
$j>m_+$ and to $0$ otherwise. Then $g f_{\ell_+}=e_{>m_+}$, so
$e_{>m_+}\in J_{\ell_+}$. In the same way there are an index $\ell_-$ and an
integer $m_-$ with $e_{<m_-}\in J_{\ell_-}$.

Now fix a pair $(i,j)$. Since $\sum_\ell f_\ell(j)=1$ in $A$, applying $\mathrm{pr}_i$ gives
$\sum_\ell \mathrm{pr}_i\bigl(f_\ell(j)\bigr)=1_{A_i}$ in the local ring $A_i$. Hence
$\mathrm{pr}_i\bigl(f_\ell(j)\bigr)$ is a unit of $A_i$ for some $\ell$. Let
$g'\in R$ be the function supported at $j$ whose value at $j$ is the element of $A$
with $i$-th coordinate $\mathrm{pr}_i\bigl(f_\ell(j)\bigr)^{-1}$ and all other
coordinates $0$. Then $g'f_\ell=e_{i,j}$, so $e_{i,j}\in J_\ell$.

Take $r\ge\max\{m_+,-m_-\}$. Then $e_{>r}=e_{>r}e_{>m_+}\in J_{\ell_+}$,
$e_{<-r}=e_{<-r}e_{<m_-}\in J_{\ell_-}$, and each $e_{i,j}$ with $|j|\le r$
lies in some $J_\ell$. Therefore every nonzero ideal of
$\prod_{k=-r}^{r}\alpha^k(\mathcal I)$ is contained in some $J_\ell$, that is,
\[
\prod_{k=-r}^{r}\alpha^k(\mathcal I)\prec\{J_1,\dots,J_m\}.
\]
Thus $\alpha$ is algebraically expansive.
\end{proof}

\subsection{Non algebraically expansive examples with NS structure}

In \cite{AH} we show that \(\mathbb Z_{(2,3)}\), a ring with two maximal ideals,  has no minimum (with respect to refinement) generator. The obstruction behind this fact motivates the construction below: in order to have a local subring, we replace $\mathbb Z_{(2,3)}$ by a \(\Bbbk\)-algebra, again with two maximal ideals, to obtain eventually $\Bbbk$-constant bisequences whose shift is not algebraically expansive, although the induced homeomorphism on the maximal spectrum is expansive.

Let $\Bbbk$ be a field and $A$ a commutative $\Bbbk$-algebra. Then $\Bbbk$ is a local subring of $A$
containing $1_A$, so we are in the setting of the general construction
$R$, $\alpha\colon R\to R$ of this section, with $B=\Bbbk$. We now choose a specific
$A$ with exactly two maximal ideals.
Let
\[
T=\Bbbk[x]\setminus\bigl((x)\cup(1-x)\bigr),
\qquad
A=T^{-1}\Bbbk[x].
\]
The ring $A$ is a domain and its maximal ideals are $\mathfrak n_0=xA$ and
$\mathfrak n_1=(1-x)A$. Indeed, the maximal ideals of $A$ correspond to the primes of
$\Bbbk[x]$ that are maximal among those disjoint from $T$. A prime ideal of $\Bbbk[x]$
is disjoint from $T$ if and only if it is contained in $(x)\cup(1-x)$, and by prime
avoidance this happens if and only if it is contained in $(x)$ or in $(1-x)$. The ideals
$(x)$ and $(1-x)$ are prime, disjoint from $T$, and incomparable (they are distinct
maximal ideals of $\Bbbk[x]$), so they are exactly the maximal elements among such
primes.

\begin{proposition}
\label{prop:not-alg-expansive}
In the setting of the preceding construction, the usual shift has an algebraic NS structure, is not algebraically expansive, although its induced homeomorphism on \(\operatorname{Max}(R)\) is expansive.
\end{proposition}

\begin{proof}
Applying Propositions~\ref{prop:NSstSeqR} and~\ref{prop:conjugacy-NS} to this
$\Bbbk$-algebra $A$ (with $B=\Bbbk$ and $\nu=2$), the shift $\alpha$ on $R$ has an
algebraic NS structure and its induced homeomorphism on the maximal spectrum
is conjugate to $(Y_2,\tau_2)$, hence it is topologically expansive.

For $a\in A\setminus\{0\}$, let $v_0(a)$ and $v_1(a)$ denote its orders of
vanishing at $x=0$ and $x=1$, respectively. These are well-defined
nonnegative integers, since every denominator in $T$ is nonzero at both
points. For $a,b\in A\setminus\{0\}$ and $n\geq0$ they satisfy
\[
v_t(ab)=v_t(a)+v_t(b)\qquad\mbox{ for }t=0,1,
\]
and
\[
a\in x^nA\iff v_0(a)\geq n,
\qquad
a\in(1-x)^nA\iff v_1(a)\geq n.
\]

Suppose, by contradiction, that $\alpha$ is algebraically expansive. Choose a
finite expansivity generator $\mathcal I=\{I_1,\ldots,I_m\}$ and
elements $f_\ell\in I_\ell$ such that $f_1+\cdots+f_m=1$. For
$t\in\{0,1\}$ and $j\in\Z$ put
\[
c_{t,j}=\max\{v_t(f_\ell(j)):1\leq\ell\leq m,\ f_\ell(j)\neq0\}.
\]
The maximum is taken over a nonempty set, because $\sum_\ell f_\ell(j)=1$.
Each $f_\ell$ is eventually scalar at both ends, and every nonzero scalar has
order zero at both $0$ and $1$. Consequently, $c_{t,j}=0$ for all but finitely
many $j$, and we can define
\[
C_t=\sum_{j\in\Z}c_{t,j}\qquad\mbox{ for }t=0,1.
\]
Choose an integer $n>\max\{C_0,C_1\}$ and consider the ideals
\[
J_0=\pi_0^{-1}(x^nA),\qquad J_1=\pi_0^{-1}((1-x)^nA).
\]
Since $x^n$ and $(1-x)^n$ are coprime in $\Bbbk[x]$, the ideals $x^nA$ and
$(1-x)^nA$ sum to $A$. Both $J_0$ and $J_1$ contain $\ker\pi_0$, and
$\pi_0(J_0+J_1)=x^nA+(1-x)^nA=A$, because $\pi_0$ is surjective. Hence
$J_0+J_1=\pi_0^{-1}(A)=R$, so $\{J_0,J_1\}$ is a generator.

Fix any $r\geq0$. For each $i$ with $|i|\leq r$, choose $\ell(i)$ such that
$f_{\ell(i)}(i)\neq0$. The ideal
\[
P=\prod_{i=-r}^{r}\alpha^i(I_{\ell(i)})
\]
contains the element $p=\prod_{i=-r}^{r}\alpha^i(f_{\ell(i)})$, whose value at
$0$ is
\[
p(0)=\prod_{i=-r}^{r}f_{\ell(i)}(i).
\]
This value is nonzero because $A$ is a domain. Moreover, for $t=0,1$,
\[
v_t(p(0))=\sum_{i=-r}^{r}v_t\bigl(f_{\ell(i)}(i)\bigr)
\leq\sum_{i=-r}^{r}c_{t,i}\leq C_t<n.
\]
Hence $p(0)\notin x^nA$ and $p(0)\notin(1-x)^nA$. Thus $p$ belongs to neither
$J_0$ nor $J_1$, and $P$ is contained in neither of these ideals. Since $r$
was arbitrary,
\[
\prod_{i=-r}^{r}\alpha^i(\mathcal I)\not\prec\{J_0,J_1\}
\qquad\text{for every }r\geq0,
\]
which contradicts algebraic expansivity.
\end{proof}

\section*{Acknowledgments}

This work is based on the master's thesis of José Pedro Mariño \cite{MarinoThesis}, completed at Universidad de la República under the supervision of Alfonso Artigue and Mariana Haim. The authors gratefully acknowledge the support received during the master's studies through the Osana Abrahamian Scholarship, funded by the Markarian donation and thank Santiago Martinchich for useful
conversations during the course of this research.

\end{document}